\documentclass[11pt]{amsart}
\usepackage{amsmath, amssymb, amsthm} 

\usepackage{dsfont}
\usepackage{comment}
\usepackage{tikz}
\usepackage{bm}
\usepackage{hyperref}

\allowdisplaybreaks
\expandafter\let\expandafter\oldproof\csname\string\proof\endcsname
\let\oldendproof\endproof
\renewenvironment{proof}[1][\proofname]{%
	\oldproof[\bf #1]%
}{\oldendproof}

\allowdisplaybreaks

\theoremstyle{plain}
\newtheorem{lemma}{Lemma}[section]
\newtheorem{theorem}[lemma]{Theorem}
\newtheorem{claim}[lemma]{Claim}
\newtheorem{proposition}[lemma]{Proposition}

\newtheorem{definition}[lemma]{Definition}

\newtheorem{fact}[lemma]{Fact}

\RequirePackage[normalem]{ulem} 
\RequirePackage{color}\definecolor{RED}{rgb}{1,0,0}\definecolor{BLUE}{rgb}{0,0,1} 

\newcommand{\girth}{\mathrm{girth}}

\title{A characterization of uniform hypergraphs having chromatic threshold $0$}

\author{Lior Gishboliner}
\address{Department of Mathematics, University of
    Toronto, Canada.} 
\email{lior.gishboliner@utoronto.ca}
\thanks{Research supported by an NSERC Discovery Grant.}

\author{Louis Wei}
\address{Department of Mathematics, University of
    Toronto, Canada.} 
\email{loui.wei@mail.utoronto.ca}

\begin{document}

\maketitle

\begin{abstract}
    The chromatic threshold $\delta_{\chi}(H)$ of an $r$-graph $H$ is the infimum $\gamma$ such that every $H$-free $n$-vertex $r$-graph $G$ with $\delta(G) \geq \gamma n^{r-1}$ satisfies 
    $\chi(G) \leq C(\gamma)$, where $C(\gamma)$ depends only on $\gamma$. 
    We characterize the $r$-graphs $H$ satisfying 
    $\delta_{\chi}(H) = 0$. This in particular gives a new proof for the case $r=2$, originally due to Allen, B{\"o}ttcher, Griffiths,
    Kohayakawa and Morris.
\end{abstract}

\section{Introduction}

The {\em chromatic threshold} $\delta_{\chi}(H)$ of a graph $H$ is the infimum $\gamma$ such that every $H$-free $n$-vertex graph $G$ with $\delta(G) \geq \gamma n$ satisfies $\chi(G) \leq C(\gamma)$, where $C(\gamma)$ is a constant depending only on $\gamma$. 
Here, $\delta(G)$ is the minimum degree of $G$. 
The study of chromatic thresholds goes back to the work of Erd\H{o}s and Simonovits \cite{ErdosSimonovits}, and has received considerable attention in the last few decades. Thomassen \cite{Thomassen2002}, answering a question of Erd\H{o}s and Simonovits, proved that 
$\delta_{\chi}(K_3) = \frac{1}{3}$. Generalizing this, Goddard and Lyle \cite{GoddardLyle2011} and independently Nikiforov \cite{Nikiforov2010} determined the chromatic threshold of every clique. An important breakthrough was the work of \L uczak and Thomass\'e \cite{LT2010}, who introduced a new booster argument and used it to show that a large family of graphs has chromatic threshold 0. Building on this work, Allen, B{\"o}ttcher, Griffiths,
Kohayakawa and Morris \cite{ABGKM} determined the chromatic threshold of every graph $H$. Their result shows that if $\chi(H) = r \geq 3$ then 
$\delta_{\chi}(H) \in 
\{ \frac{r-3}{r-2}, \frac{2r-5}{2r-3}, 
\frac{r-2}{r-1} \}$, and characterizes the graphs $H$ attaining each value. In particular, this gives a characterization of the graphs $H$ having chromatic threshold 0. Let us state this characterization:

\begin{definition}[near-acyclic]\label{def:near-acyclic}
A graph $H$ is {\em near-acyclic} if there is a partition $V(H) = V_1 \cup V_2$ such that $V_2$ is independent, $H[V_1]$ is a forest, and the following holds: Let $v_2 \in V_2$, let $T$ be a connected component of $H[V_1]$, and let $V(T) = A \cup B$ be the unique proper 2-coloring of $T$. Then $v_2$ has neighbors in at most one of the sets $A,B$.
\end{definition}

\begin{theorem}[\cite{ABGKM}]\label{thm:near-acyclic}
For a graph $H$, $\delta_{\chi}(H) = 0$ if and only if $H$ is near-acyclic.
\end{theorem}

In this paper, we will generalize Theorem \ref{thm:near-acyclic} to $r$-uniform hypergraphs ($r$-graphs for short). 
The chromatic number $\chi(G)$ of a hypergraph $G$ is 
the least number of colors in a coloring of $V(G)$ in which no edge is monochromatic.\footnote{This corresponds to so-called {\em weak colorings}. In contrast, in a strong coloring, the vertices of each edge are required to have distinct colors.}
We denote by $\delta(G)$ the minimum vertex-degree of a hypergraph $G$. 

\begin{definition}[chromatic threshold]
    The {\em chromatic threshold} $\delta_{\chi}(H)$ of an $r$-graph $H$ is the infimum $\gamma$ such that every $H$-free $n$-vertex $r$-graph $G$ with $\delta(G) \geq \gamma n^{r-1}$ satisfies 
    $\chi(G) \leq C(\gamma)$, for some $C(\gamma)$ depending only on $\gamma$.\footnote{Earlier works \cite{BBHLM,BaloghLenz} normalize vertex degrees by $\binom{n}{r-1}$ instead of by 
    $n^{r-1}$. Thus our definition of the chromatic threshold differs from theirs by a factor of $\frac{1}{(r-1)!}$. Since we are only dealing with the case where the threshold is 0, this will not matter.} 
\end{definition}

The study of chromatic thresholds for hypergraphs was initiated by Balogh, Butterfield, Hu, Lenz and Mubayi \cite{BBHLM}. One of the key questions left open by this work is to characterize the $r$-graphs having chromatic threshold 0. This question was further studied by Balogh and Lenz \cite{BaloghLenz}, who obtained sufficient and necessary conditions for an $r$-uniform hypergraph $H$ to satisfy 
$\delta_{\chi}(H) = 0$. To state these results, we need some definitions: 
\begin{definition}[cycle, girth, hyperforest, hypertree]
A (Berge) {\em cycle} in a hypergraph is a sequence of distinct vertices $v_1,\dots,v_k$ and a sequence of distinct edges $e_1,\dots,e_k$, where $k \geq 2$, such that $v_i,v_{i+1} \in e_i$ for every $1 \leq i \leq k$, with indices taken modulo $k$. A hypergraph is a hyperforest if it has no Berge cycle. The {\em girth} of a hypergraph $G$, denoted $\girth(G)$, is the shortest length of a cycle in $G$ (or $\infty$ if $G$ is a hyperforest). A hypergraph $G$ is a {\em hypertree} if it is a connected hyperforest, where a hypergraph is {\em connected} if for every pair of vertices $x,y$, there is a sequence of edges $e_1,\dots,e_k$ with $x \in e_1$, $y \in e_k$, and $e_i \cap e_{i+1} \neq \emptyset$ for every $1 \leq i \leq k-1$. This notion of a hypertree is sometimes called a {\em linear/loose hypertree}. It is not hard to see that the edges of a hypertree can be ordered as $e_1,\dots,e_k$ so that 
$|e_i \cap (e_1 \cup \dots \cup e_{i-1})| = 1$ for every $2 \leq i \leq k$. A {\em component} of a hyperforest $F$ is a maximal connected subhypergraph of $F$.  
\end{definition}

An {\em $r$-partition} of an $r$-graph $H$ is a map $\phi : V(H) \rightarrow [r]$ such that $\phi|_e$ is bijective for every edge $e \in E(H)$ (i.e., each edge receives each of the $r$ colors). 
An $r$-graph is {\em $r$-partite} if it has an $r$-partition. It is easy to see that every $r$-uniform hyperforest is $r$-partite. 

The following definitions appear in \cite{BaloghLenz}:

\begin{definition}[(strongly) unifoliate $r$-partite]
\hfill
\begin{itemize}
    \item An $r$-graph $H$ is 
    {\em unifoliate $r$-partite} if there is a partition $V(H) = V_1 \cup \dots \cup V_r$ such \nolinebreak that:
    \begin{enumerate}
        \item[1.] Every edge of $H$ is either contained in $V_1$ or intersects each of the sets $V_1,\dots,V_r$.
        \item[2.] $H[V_1]$ is a hyperforest.
        \item[3.] If a cycle $C$ contains exactly one edge from $H[V_1]$, then $C$ contains vertices from two different components of $H[V_1]$.
    \end{enumerate}
    \item 
    $H$ is {\em strongly unifoliate $r$-partite} if $H$ is unifoliate $r$-partite and moreover, in a partition $V(H) = V_1 \cup \dots \cup V_r$ as above, there is no sequence of edges $e_1,\dots,e_k$ such that 
    \linebreak 
    $e_i \cap e_{i+1} \cap (V_2 \cup \dots \cup V_r) \neq \emptyset$ for every $1 \leq i \leq k-1$, and there are distinct vertices 
    $x \in e_1, y \in e_k$ which belong to the same component of $H[V_1]$. 
\end{itemize}
\end{definition}

For $r \geq 3$, Balogh and Lenz \cite{BaloghLenz} proved that if $H$ is strongly unifoliate $r$-partite then $\delta_{\chi}(H) = 0$, and if $\delta_{\chi}(H) = 0$ then $H$ is unifoliate $r$-partite. Thus, this gave a sufficient and a necessary condition, but the problem of obtaining a characterization remains open. It turns out that the correct characterization is given by the following third definition (which is weaker than strongly unifoliate $r$-partite and stronger than unifoliate $r$-partite).

\begin{definition}[monochromatic-tree-neighborhood (MTN) $r$-partite]\label{def:charac}
    An $r$-graph $H$ is {\em MTN $r$-partite} if there is a partition $V(H) = V_1 \cup \dots \cup V_r$ such that:
    \begin{enumerate}
        \item[1.] Every edge of $H$ is either contained in $V_1$ or intersects each of the sets $V_1,\dots,V_r$.
        \item[2.] $H[V_1]$ is a hyperforest.
        \item[3.] Let $T_1,\dots,T_m$ be the components of $H[V_1]$. There exists an $r$-partition $\phi_i : T_i \rightarrow [r]$ for $i \in [m]$, and there is a vector
        $c(v) = (c_1(v),\dots,c_m(v)) \in [r]^m$ for every $v \in V_2 \cup \dots \cup V_r$, such that for every $v \in V_2 \cup \dots \cup V_r$, $i \in [m]$ and $u \in V(T_i)$, if there is an edge of $H$ containing both $u,v$ then $\phi_i(u) = c_i(v)$. 
    \end{enumerate}
\end{definition}

Roughly speaking, the third item in Definition \ref{def:charac} states that every vertex 
$v \in V_2 \cup \dots \cup V_r$ only has neighbors of one color in each component $T_i$. I.e., all neighbors of $v$ in $T_i$ have color $c_i(v)$ under the $r$-partition $\phi_i$ of $T_i$. It is not hard to see that for $r=2$ (i.e., for graphs), Definition \ref{def:charac} specializes to near-acyclicity (see Definition \ref{def:near-acyclic}). Our main result is that Definition \ref{def:charac} characterizes the $r$-graphs having chromatic threshold 0.

\begin{theorem}\label{thm:main}
An $r$-graph $H$ satisfies $\delta_{\chi}(H) = 0$ if and only if $H$ is MTN $r$-partite. 
\end{theorem}

\noindent
The proof of Theorem \ref{thm:main} in particular gives a new proof of the graph case, i.e., Theorem \ref{thm:near-acyclic}.

Let us prove that MTN $r$-partiteness indeed sits between unifoliate $r$-partiteness and strong unifoliate $r$-partiteness. (This follows from Theorem \ref{thm:main} and the results of \cite{BaloghLenz}, but it is instructive to see how these definitions relate).

\begin{proposition}
\hfill
\begin{enumerate}
    \item If $H$ is MTN $r$-partite then $H$ is unifoliate $r$-partite.
    \item If $H$ is strongly unifoliate $r$-partite then $H$ is MTN $r$-partite.
\end{enumerate}
\end{proposition}
\begin{proof}
For Item 1, suppose that $H$ is MTN $r$-partite, and let $V_1,\dots,V_r$ be a witnessing partition. To show that $H$ is unifoliate $r$-partite, consider any cycle $C$ of $H$, and suppose that $C$ contains exactly one edge $e$ of $H[V_1]$. Let $i \in [m]$ such that $e \in E(T_i)$, and suppose by contradiction that $C$ contains no vertices from any other component of $H[V_1]$; i.e., $V(C) \cap V_1 \subseteq V(T_i)$. Write the edges of $C$ as $e_1,\dots,e_k = e$. 
By assumption, we have
$e_1,\dots,e_{k-1} \in E(V_1,\dots,V_r)$. 
In particular, we have $k \geq 3$, because having $k=2$ would force $e_1 \subseteq H[V_1]$.
Consider the cycle vertices 
$x \in e_1 \cap e_k$ and 
$y \in e_{k-1} \cap e_k$; so $x,y \in V(T_i)$ and $\phi_i(x) \neq \phi_i(y)$ (as $x,y$ are contained together in an edge, namely $e$).
Without loss of generality, 
$\phi_i(x) = 1, \phi_i(y) = 2$.
For $1 \leq j \leq k-1$, let $z_j$ be the unique element in $e_j \cap V_1 \subseteq V(T_i)$. In particular, $z_1 = x$ and $z_{k-1} = y$. Let 
$2 \leq j \leq k-1$ be minimal such that 
$\phi_i(z_j) \neq 1$. Let $v \in e_{j-1} \cap e_j$. 
Note that $v \notin V_1$, because otherwise
$z_{j-1} = v = z_j$, which is impossible as $\phi_i(z_{j-1}) = 1 \neq \phi_i(z_j)$ (by the minimality of $j$). Hence, 
$v \in V_2 \cup \dots \cup V_r$. As the edge $e_{j-1}$ contains both $z_{j-1},v$ and the edge
$e_j$ contains both $z_j,v$, we have (by Item 3 in Definition \ref{def:charac}) that
$\phi_i(z_{j-1}) = c_i(v) = \phi_i(z_j)$, again giving a contradiction.

For Item 2, suppose that $H$ is strongly unifoliate $r$-partite, and let $V_1,\dots,V_r$ be a witnessing partition. We need to show that $H$ satisfies Item 3 in Definition \ref{def:charac}. Let $T_1,\dots,T_m$ be the components of $H[V_1]$. We show that the $r$-partition $\phi_i$ of $T_i$ can be taken arbitrarily. Indeed, fix any 
$v \in V_2 \cup \dots \cup V_r$.
By the definition of strong unifoliate $r$-partiteness, there are no distinct vertices $x,y \in V(T_i)$ such that $v$ is contained in an edge with each of the vertices $x,y$ (two such edges $e_1,e_2$ would violate the definition of strong unifoliate $r$-partiteness). So we can set $c_i(v)$ to be the color (under $\phi_i$) of the unique neighbor of $v$ in $T_i$, if such a neighbor exists. 
\end{proof}


To end this section, we note that there have recently been several additional works on chromatic thresholds and related parameters in graphs; see
\cite{EbsenSchacht2020,GLWX,GHL,HLRX,KLSWWX,LSSX,WX} for a non-exhaustive list. Some of these works study the so-called homomorphism- and VC-thresholds. It may be interesting to consider analogues of these parameters for $r$-uniform hypergraphs.

\vspace{0.5cm}

\noindent
{\bf Paper Organization:}
The rest of this paper is organized as follows. In Section \ref{sec:lower bound} we prove the ``only if" direction of Theorem \ref{thm:main}. Section \ref{sec:prelim} contains some preliminary lemmas, which are then used in Section \ref{sec:upper bound} to prove the ``if" direction of Theorem \ref{thm:main}.

\vspace{0.5cm}

\noindent
{\bf AI Declaration:} A first proof of Theorem \ref{thm:main} was found by ChatGPT. It was then simplified via further conversations with ChatGPT, leading to the current proof. The authors rewrote the proof and take full responsibility for its correctness.

\section{Positive chromatic threshold}\label{sec:lower bound}
Here we prove the ``only if" direction of Theorem \ref{thm:main}. We begin with some preliminaries. For $r$-graphs $G,H$, 
a {\em homomorphism} from $G$ to $H$ is a map 
$\varphi : V(G) \rightarrow V(H)$ such that 
$\varphi(e) \in E(H)$ for every $e \in E(G)$ (where $\varphi(e) := \{\varphi(x) : x \in e\}$). We say that $G$ is homomorphic to $H$ if there exists a homomorphism from $G$ to $H$. 
The following is a high-girth sparsification lemma for hypergraphs, analogous to results of Ne\v{s}et\v{r}il and Zhu~\cite{NesetrilZhu2004}. For a proof, see \cite{GLWW}.

\begin{lemma}[High-girth sparsification]\label{lem:high-girth sparsification}
Let $G$ be an $r$-graph and let $g \ge 2$.
There exists an $r$-graph $G'$ such that $G'$ is homomorphic to $G$, $\chi(G') = \chi(G)$, and 
$\girth(G') > g$. 
\end{lemma}

The high chromatic number in our construction comes from so-called {\em shift hypergraphs}. (We note that previous constructions, say in \cite{ABGKM,ErdosSimonovits,LT2010}, used Kneser graphs or Borsuk graphs.)

\begin{definition}[shift hypergraph]
Let $r,s \geq 2$ and $M \geq 1$ be integers. The {\em shift hypergraph} $S^{(r)}(M,s)$ has vertex-set $\binom{[M]}{s}$ and the following edge-set: for every $(s+r-1)$-subset 
$1 \leq a_1 < \dots < a_{s+r-1} \leq M$, the $r$-tuple 
\begin{equation}\label{eq:shift hypergraph edge}
e_{a_1,\dots,a_{s+r-1}} := 
\big\{
\{a_i,a_{i+1},\dots,a_{i+s-1}\} : 1 \leq i \leq r \big\}
\end{equation}
is an edge of $S^{(r)}(M,s)$.
\end{definition}

It is well-known that shift hypergraphs have unbounded chromatic number. This follows from the hypergraph Ramsey theorem. For completeness, we give the short proof.
\begin{lemma}\label{lem:shift hypergraphs chromatic number}
For all $r,s \geq 2$ and $C > 0$, there exists $M_0 = M_0(r,s,C)$ such that for every $M \geq M_0$ it holds that $\chi(S^{(r)}(M,s)) > C$.
\end{lemma}
\begin{proof}
    Consider any $C$-coloring of 
    $V(S^{(r)}(M,s)) = \binom{[M]}{s}$. By the hypergraph Ramsey theorem, if $M$ is large enough then there exists a monochromatic clique of size $s+r-1$. It is easy to see that this gives a monochromatic edge of $S^{(r)}(M,s)$. Thus, 
    $S^{(r)}(M,s)$ is not $C$-colorable, as required.
\end{proof}

The construction used to prove the lower bound in Theorem \ref{thm:main} has the following structure: We start with the shift hypergraph $S^{(r)}(M,s)$ on a vertex-set $X$ (for an appropriately chosen $s$ and with $M$ large enough). In fact, we will take a high-girth sparsification of $S^{(r)}(M,s)$, thus guaranteeing that every small subgraph of $X$ is a hyperforest. We will then add $r$ equal-sized vertex-sets $Y_1,\dots,Y_r$ and the complete $r$-partite $r$-graph $(Y_1,\dots,Y_r)$. We should think of $|X|$ as negligible compared to $|Y_1| = \dots = |Y_r|$. Note that the resulting hypergraph is already guaranteed to have large chromatic number (since 
$\chi(S^{(r)}(M,s))$ is large, by Lemma \ref{lem:shift hypergraphs chromatic number}), and the vertices in $Y_1 \cup \dots \cup Y_r$ already have degrees of the order $n^{r-1}$ (since $|Y_1|,\dots,|Y_r| = (\frac{1}{r} - o(1))n$). 
What remains is to add edges of type $(X,Y_2,\dots,Y_r)$ in order to guarantee that the vertices of $X$ also have large degrees, while not creating a copy of the given forbidden $r$-graph $H$, which is assumed to not be MTN $r$-partite. Recall that every small subgraph of $X$ (say, on at most $v(H)$ vertices) is a hyperforest. We would like to guarantee that each such hyperforest $F$ has an $r$-partition $\phi : F \rightarrow [r]$ such that for every component $T$ of $F$ and for every 
$y \in Y_2 \cup \dots \cup Y_r$, all neighbors of $y$ in $V(T)$ have the same color (meaning that there is $j \in [r]$ such that for every 
$x \in V(T)$, if there is an edge containing $x,y$, then $\phi(x) = j$). 
This would guarantee that every subgraph of the construction on at most $v(H)$ vertices is MTN $r$-partite, and hence the construction is $H$-free.
Choosing the edges of type $(X,Y_2,\dots,Y_r)$ so as to guarantee this property is the most challenging part of the proof.

To define the edges of type $(X,Y_2,\dots,Y_r)$, we will identify each $Y_i$ (for $2 \leq i \leq r$) with the power set $2^{[M]}$ (where $[M]$ is the ground set of $S^{(r)}(M,s)$).\footnote{More precisely, each $Y_k$ ($2 \leq k \leq r$) will be a blowup of $2^{[M]}$.} We will define an ``acceptance rule" relating a vertex 
$A = \{a_1 < \dots < a_s\} \in \binom{[M]}{s}$ of 
$S^{(r)}(M,s)$ and a set $Z \in 2^{[M]}$, and only add an edge 
$(A,Z_2,\dots,Z_r) \in E(X,Y_2,\dots,Y_r)$ if each of $Z_2,\dots,Z_r$ ``accepts" $A$ (i.e., if the rule is satisfied). 
(Strictly speaking, the vertices of $X$ will not be vertices of $S^{(r)}(M,s)$ but rather vertices of its high-girth sparsification, but the reader can ignore this for the time being.)
To define this rule, we need some additional notation. First, for each edge 
$e \in E(S^{(r)}(M,s))$, we enumerate the vertices of $e$ in the natural way.

\begin{definition}[$A_i(e)$]
    Let $e = e_{a_1,\dots,a_{s+r-1}}$ be an edge of 
    $S^{(r)}(M,s)$, as in 
    \eqref{eq:shift hypergraph edge}. For
    $1 \leq i \leq r$, \nolinebreak denote 
    $$
    A_i(e) := \{a_i,a_{i+1},\dots,a_{i+s-1}\}.
    $$
\end{definition}

\noindent
From now on we will assume, for simplicity, that $s$ is divisible by $r$. 

\begin{definition}[$P_k(A)$]
    For each $A = \{a_1 < \dots < a_s\} \in \binom{[M]}{s}$ and $k \in [r]$, define
    $$
    P_k(A) := \{ a_\ell : 1 \leq \ell \leq s, \; 
    \ell \equiv k \; \; (\mathrm{mod} \; \; r) \}.  
    $$
\end{definition}

\noindent
In other words, $P_k(A)$ is the set of all elements whose position in $A$ is congruent to $k$ modulo $r$.
Therefore, $|P_k(A)| = \frac{s}{r}$ for every $k \in [r]$, and the sets $P_1(A),\dots,P_r(A)$ partition $A$. Also, every $r$ consecutive elements of $A$ contain one element from each of the sets $P_1(A),\dots,P_r(A)$.

\noindent
The following is a simple but important property relating the above definitions. 

\begin{lemma}\label{lem:P_k}
    Let $e \in S^{(r)}(M,s)$ and
    $i,j,k \in [r]$. 
    Then 
    $$
    \big|
    P_k(A_i(e)) \setminus P_{k+i-j}(A_j(e))
    \big| \leq 1,
    $$
    where the subscript is taken modulo $r$.
\end{lemma}
\begin{proof}
    Suppose that $e = e_{a_1,\dots,a_{s+r-1}}$ (as in \eqref{eq:shift hypergraph edge}). 
    It is easy to see that 
    $|A_i(e) \setminus A_j(e)| = |j-i| \leq r-1$, and that the elements of $A_i(e) \setminus A_j(e)$ are consecutive elements of $e$. Indeed, if 
    $i < j$ then 
    \linebreak $A_i(e) \setminus A_j(e) = 
    \{a_i,a_{i+1},\dots,a_{j-1}\}$, and if 
    $j < i$ then
    $A_i(e) \setminus A_j(e) = 
    \{ a_{j+s},a_{j+s+1},\dots,a_{i+s-1}\}$. 
    Observe also that if
    $a_{\ell} \in P_k(A_i(e))$ and 
    $a_{\ell} \in A_j(e)$ then 
    $a_{\ell} \in P_{k+i-j}(A_j(e))$. Indeed, 
    as $A_i(e) = \{a_i,\dots,a_{i+s-1}\}$, the fact that $a_{\ell} \in P_k(A_i(e))$ means that 
    $\ell-i+1 \equiv k \pmod{r}$. But then also
    $\ell-j+1 \equiv k+i-j \pmod{r}$, and hence 
    $a_{\ell} \in P_{k+i-j}(A_j(e))$. 
    Finally, note that 
    $A_i(e) \setminus A_j(e)$ has at most one element of $P_k(A_i(e))$, because it is a set of at most $r-1$ consecutive elements of $e$. Combining all of the above proves the lemma.
\end{proof}

\noindent
We may now define the aforementioned acceptance rule.

\begin{definition}[acceptance rule]
A set $Z \in 2^{[M]}$ {\em accepts} a vertex
$A \in \binom{[M]}{s}$ if $Z \cap A = P_1(A)$.\footnote{This choice is somewhat arbitrary. We could replace this by requiring that $Z \cap A = P_k(A)$ for any given $k \in [r]$, or, more loosely, that $Z$ contains significantly more elements of $P_k(A)$ than any other $P_{k'}(A)$, 
$k' \in [r] \setminus \{k\}$.}
\end{definition}

\noindent
It is easy to see that every $A \in \binom{[M]}{s}$ is accepted by exactly $2^{M-s}$ sets 
$Z \in 2^{[M]}$ (because $Z \cap A$ is prescribed, but there are no restrictions on $Z \setminus A$).

The following is the main lemma we will need.
\begin{lemma}\label{lem:hypertree consistent coloring}
    Let $r \geq 2$ and $M,t \geq 1$ be integers, and let $s \geq rt$ be divisible by $r$.
    Let $T$ be a hypertree on $t$ vertices, and let $\psi$ be a homomorphism from $T$ to 
    $S^{(r)}(M,s)$.
    Then there is an $r$-partition $\phi$ of $T$ with the following property: For every $Z \in 2^{[M]}$, there exists a color $c \in [r]$ such that for every $v \in V(T)$, if $Z$ accepts 
    $\psi(v)$, then $\phi(v) = c$.
\end{lemma}
\begin{proof}
    If $v(T) = 1$ then the assertion is trivial, so assume that $v(T) > 1$.
    We start by defining $\phi$. 
    Order the edges of $T$ as $f_1,\dots,f_q$, where 
    $|f_h \cap (f_1 \cup \dots \cup f_{h-1})| = 1$ for every $2 \leq h \leq q$. We will define 
    $\phi|_{f_h}$ for $h = 1,\dots,q$, one by one. 
    Let $e := \psi(f_1) \in E(S^{(r)}(M,s))$ (here we use that $\psi$ is a homomorphism). 
    For each $v \in f_1$, there is a unique 
    $i \in [r]$ such that $\psi(v) = A_i(e)$, and we set $\phi(v) := i$.
    
    Now let 
    $2 \leq h \leq q$, and suppose that we already defined the restriction of $\phi$ to 
    $f_1,\dots,f_{h-1}$. Let $u$ be the unique vertex in $f_h \cap (f_1 \cup \dots \cup f_{h-1})$.
    Let $e := \psi(f_h) \in E(S^{(r)}(M,s))$ (again, using that $\psi$ is a homomorphism). 
    Since $\psi(u) \in e$, there is a unique
    $i \in [r]$ such that $\psi(u) = A_i(e)$. Now fix any $v \in f_h \setminus \{u\}$. Again we have
    $\psi(v) \in e$, so there is a unique $j \in [r]$ such that $\psi(v) = A_j(e)$. 
    Let also $k := \phi(u)$ (which is already defined, as $u \in f_1 \cup \dots \cup f_{h-1}$). Now define
    $$
    \phi(v) := 
    \big( k + j - i \; \; (\mathrm{mod} \; r) \big) \in [r].
    $$
    This coloring of $f_h$ can be described as follows: 
    Go over the vertices of $e = \psi(f_h)$ in the cyclic order $\psi(u) = 
    A_i(e),A_{i+1}(e),\dots,A_r(e),A_1(e),\dots,A_{i-1}(e)$, and assign these vertices (or rather, their preimages under $\psi$) the colors 
    $k,k+1,\dots,r,1,\dots,k-1$. (In particular, this is consistent with $\phi(u) = k$.) This completes the definition of $\phi$.
    The key property of $\phi$ is as follows:
    \begin{fact}\label{fact:cyclic coloring}
    Let $f \in E(T)$, let $u,v \in f$, put $e := \psi(f)$, and let 
    $i,j \in [r]$ be such that 
    $\psi(u) = A_i(e),\psi(v) = A_j(e)$. Then
    $$
    \phi(v) - \phi(u) \equiv j - i \pmod{r}.
    $$
    \end{fact}
    \noindent
    This follows from the definition of $\phi$.
    
    Let us now verify that $\phi$ has the desired property. So fix any set $Z \in 2^{[M]}$. Our goal is to show that for all $u,v \in V(T)$, if $Z$ accepts both $\psi(u)$ and $\psi(v)$ then
    $\phi(u) = \phi(v)$ (i.e., $u,v$ have the same color). To that end, let
    $u = w_0,g_1,w_1,\dots,g_p,w_p = v$ be the unique $u,v$-path in $T$, where $w_0,\dots,w_p \in V(T)$ and $g_1,\dots,g_p \in E(T)$. 
    For $0 \leq h \leq p$, define
    $$
    Q_h := P_{1+\phi(u)-\phi(w_h)}(\psi(w_h)),
    $$
    so that $Q_0 = P_1(\psi(u))$.
    We claim that
    \begin{claim}\label{claim:color propagation}
        For every $0 \leq h \leq p$, it holds that 
        $|Q_0 \setminus Q_h| \leq h$.
    \end{claim}
    \begin{proof}
        The proof is by induction on $h$, and the base case $h=0$ is trivial. Let now 
        $1 \leq h \leq p$. By the induction hypothesis, we have 
        $|Q_0 \setminus Q_{h-1}| \leq h-1$. We claim that $|Q_{h-1} \setminus Q_h| \leq 1$. Indeed, consider the vertices $w_{h-1},w_h$, both belonging to the edge $g_h \in E(T)$. 
        Put $e := \psi(g_h)$, and let $i,j \in [r]$ such that $\psi(w_{h-1}) = A_i(e)$, $\psi(w_h) = A_j(e)$. 
        By Fact \ref{fact:cyclic coloring}, 
        $\phi(w_h) - \phi(w_{h-1}) \equiv j-i \pmod{r}$.
        Set also 
        $$
        k := 1 + \phi(u) - \phi(w_{h-1}),
        $$
        so that 
        $$
        1 + \phi(u) - \phi(w_h)  
        = 1 + (\phi(u)-\phi(w_{h-1})) + 
        (\phi(w_{h-1}) - \phi(w_h))
        \equiv k + i - j \pmod{r}.
        $$
        Observe that by the definition of the sets $Q_{h-1},Q_h$, we have
        $$
        Q_{h-1} = P_k(A_i(e)), 
        \qquad
        \text{and}
        \qquad
        Q_h = P_{k + i - j}(A_j(e)),
        $$
        with the subscript taken modulo $r$. Now, by Lemma \ref{lem:P_k},
        $|Q_{h-1} \setminus Q_h| \leq 1$, as claimed. Finally, 
        $|Q_0 \setminus Q_h| \leq 
        |Q_0 \setminus Q_{h-1}| + 
        |Q_{h-1} \setminus Q_h| \leq (h-1) + 1 = h$, completing the proof of Claim \ref{claim:color propagation}.
    \end{proof}

    Taking $h := p$ in Claim \ref{claim:color propagation} (so that $w_p = v$), we get that 
    \begin{equation}\label{eq:P_1(u),P_1(v)}
    |P_1(\psi(u)) \setminus P_{1+\phi(u) - \phi(v)}(\psi(v))| = |Q_0 \setminus Q_p| \leq p < t,
    \end{equation}
    where the last inequality holds because $w_0,\dots,w_p$ are $p+1$ distinct vertices of $T$, and $v(T) = t$. Finally, as $Z$ accepts both $\psi(u),\psi(v)$, we have 
    $Z \cap \psi(u) = P_1(\psi(u))$
    and 
    $Z \cap \psi(v) = P_1(\psi(v))$. In particular, 
    $P_1(\psi(u)) \subseteq Z$, and $Z$ is disjoint from $P_k(\psi(v))$ for all $k \neq 1$. But 
    $|P_1(\psi(u))| = \frac{s}{r} \geq t$, so by \eqref{eq:P_1(u),P_1(v)}, we have 
    $Z \cap P_{1+\phi(u) - \phi(v)}(\psi(v)) \neq \emptyset$. This is only possible if 
    $1+\phi(u) - \phi(v) = 1$, namely $\phi(u) = \phi(v)$. This completes the proof of Lemma \ref{lem:hypertree consistent coloring}.
\end{proof}

\noindent
Finally, we prove the lower bound in Theorem \ref{thm:main}, which clearly follows from the following theorem:
\begin{theorem}\label{thm:construction}
    For all $r \geq 2$ and $h \geq 1$, there exists $\gamma > 0$ such that the following holds. For every $C$ and large enough $n$, there exists an $n$-vertex $r$-graph $G$ with 
    $\delta(G) \geq \gamma n^{r-1}$ and
    $\chi(G) > C$, such that every subgraph of $G$ on $h$ vertices is MTN $r$-partite.
\end{theorem}
\begin{proof}
    Set $s := rh$. 
    Choose a large enough $M$ such that $S := S^{(r)}(M,s)$ satisfies $\chi(S) > C$; this is possible by Lemma \ref{lem:shift hypergraphs chromatic number}. Apply Lemma \ref{lem:high-girth sparsification} to $S$ with parameter $g := h$ to obtain an $r$-graph $S'$ such that 
    $S'$ is homomorphic to $S$, 
    $\chi(S') = \chi(S) > C$, and $\girth(S') > h$. Fix a homomorphism $\psi : S' \rightarrow S$.

    We construct the desired $r$-graph $G$ as follows. Start from $S'$, and denote $X := V(S')$. Add disjoint sets $Y_1,\dots,Y_r$ with $|Y_1| = \dots = |Y_r| = N$, for $N \gg |X|$ which is divisible by $2^M$. Add the complete $r$-partite $r$-graph $(Y_1,\dots,Y_r)$. For each $2 \leq k \leq r$, fix a map 
    $\zeta_k : Y_k \rightarrow 2^{[M]}$ such that 
    $|\zeta_k^{-1}(Z)| = \frac{N}{2^M}$ for every 
    $Z \in 2^{[M]}$ (i.e., all fibers of $\zeta_k$ have the same size). 
    For $v \in S'$ and 
    $y_2 \in Y_2,\dots,y_r \in Y_r$, add the edge 
    $\{v,y_2,\dots,y_r\}$ if and only if 
    $\zeta_k(y_k) \in 2^{[M]}$ accepts 
    $\psi(v) \in V(S) = \binom{[M]}{s}$ for every 
    $k = 2,\dots,r$.
    Denote the resulting hypergraph by $G$ and put 
    $n := |V(G)| = rN + |X| = (1+o(1))rN$. 

    \begin{claim}
        $\delta(G) \geq (1-o(1)) \cdot 
        (2^s r)^{-r+1}
        n^{r-1}$.
    \end{claim}
    \begin{proof}
        First, for every $y \in Y_1 \cup \dots \cup Y_r$ we have 
        $d(y) \geq N^{r-1} \geq 
        (1-o(1)) r^{-r+1} n^{r-1}$, due to the complete $r$-partite $r$-graph $(Y_1,\dots,Y_r)$. Now fix any 
        $x \in X = V(S')$, and put 
        $A := \psi(x) \in \binom{M}{s}$. 
        As observed above, there are exactly 
        $2^{M-s}$ sets $Z \in 2^{[M]}$ which accept $A$. This means that for every 
        $2 \leq k \leq r$, there are exactly 
        $2^{-s}N$ vertices $y_k \in Y_k$ such that $\zeta_k(y_k)$ accepts $A$. It follows that 
        $d(x) \geq (2^{-s}N)^{r-1} = 
        (1-o(1)) \cdot (2^s r)^{-r+1} n^{r-1}$, as required.
    \end{proof}

    \begin{claim}
        Every subgraph of $G$ on $h$ vertices is MTN $r$-partite.
    \end{claim}
    \begin{proof}
        Let $H$ be a subgraph of $G$ on $h$ vertices, and let $V_k := V(H) \cap Y_k$ for $2 \leq k \leq r$ and 
        $V_1 := V(H) \cap (X \cup Y_1)$. Then by the definition of $G$, every edge of $H$ is contained in $V_1$ or belongs to $E(V_1,\dots,V_r)$. Also, since $\girth(G[V_1]) \geq \girth(S') > h$, we have that $H[V_1]$ is a forest (note that the vertices of $Y_1$ are isolated in $G[V_1]$).

        It remains to show that Item 3 in Definition \ref{def:charac} holds. So let $T_1,\dots,T_m$ be the components of $H[V_1]$ (thus, $T_1,\dots,T_m$ are hypertrees). 
        For each $i \in [m]$, either $T_i \subseteq S' = G[X]$, or $T_i$ is an isolated vertex belonging to $Y_1$. First, fix any $i \in [m]$ for which $T_i \subseteq S'$. 
        Note that $s = rh \geq r \cdot v(T_i)$.
        Also, $\psi|_{V(T_i)}$ is clearly a homomorphism from $T_i$ to $S$. 
        Hence, by Lemma \ref{lem:hypertree consistent coloring}, there exists an $r$-partition $\phi_i$ of $T_i$ having the following property: For every $Z \in 2^{[M]}$, there exists 
        $c_i(Z) \in [r]$ such that for every 
        $v \in V(T_i)$, if $Z$ accepts $\psi(v)$ then $\phi_i(v) = c_i(Z)$. 
        For each $2 \leq k \leq r$ and $y \in Y_k$, define
        $c_i(y) := c_i(\zeta_k(y))$. 
        Finally, for $i \in [m]$ such that $T_i$ consists of an isolated vertex $v \in Y_1$, color this vertex arbitrarily (i.e., choose $\phi_i(v)$ arbitrarily), and define 
        $c_i(y) := \phi_i(v)$ for all 
        $y \in Y_2 \cup \dots \cup Y_r$.
        It is now easy to see that Item 3 holds for this choice of 
        $c(y) := (c_1(y),\dots,c_m(y))$ for 
        $y \in Y_2 \cup \dots \cup Y_r$.
    \end{proof}
    \noindent
    The above two claims, together with $\chi(G) \geq \chi(S') > C$, complete the proof of the theorem; we may take 
    $\gamma := \frac{1}{2}(2^s r)^{-r+1}$.
\end{proof}

\section{Preliminary lemmas}\label{sec:prelim}
Here we introduce some results to be used in the proof of the ``if" direction of Theorem \ref{thm:main}. 
The following lemma is the well-known fact that complete $k$-partite $k$-graphs are Sidorenko, see e.g.~\cite{Sidorenko}. Let $K^{(k)}(s_1,\ldots,s_k)$ denote the complete $k$-partite $k$-graph with parts of sizes $s_1,\dots,s_k$.


\begin{lemma}\label{lem:kst}
Let $k \geq 1$ and $s_1,\ldots,s_k \geq 1$ be integers and $0< \gamma \le1$. Let $G$ be an $n$-vertex $k$-graph with $e(G) \geq \gamma n^k$. 
Then there are at least 
$\gamma^{s_1 \cdots s_k}n^{s_1 + \dots + s_k}$ homomorphisms from $K^{(k)}_{s_1,\dots,s_k}$ to \nolinebreak $G$. 
\end{lemma}

\subsection{Pair covers of hypergraphs avoiding a fixed hypertree}

Here we consider $r$-graphs avoiding copies of a fixed hypertree. More precisely, we will require the copies to be color-preserving, in the following sense. 
In what follows, we consider $r$-graphs $G$ whose edges are ordered.

\begin{definition}[directed $r$-graph]
    A {\em directed $r$-graph} $G$ consists of a vertex-set $V(G)$ and an edge-set 
    $E(G) \subseteq V(G)^r$, such that each edge consists of distinct vertices.
\end{definition}

\begin{definition}[$r$-partitioned embedding]\label{def:embedding of r-colored tree}
    Let $F$ be an $r$-graph and let 
    $\phi : V(F) \rightarrow [r]$ be an $r$-partition of $F$. Let $G$ be an $r$-graph with ordered edges. An
    \emph{embedding of $(F,\phi)$ into $G$} is an injection $\psi : V(F) \to V(G)$ such that the following holds: Let $e \in E(F)$ and write 
    $e = \{v_1,\dots,v_r\}$, where $\phi(v_i) = i$ for every $i \in [r]$. Then 
    $(\psi(v_1),\ldots,\psi(v_r))\in E(G)$.
\end{definition}

Definition \ref{def:embedding of r-colored tree} can also be paraphrased as follows: For each edge
$f = (x_1,\dots,x_r) \in E(G)$, assign to $f$ the coloring which colors $x_j$ with color $j$ for every $j \in [r]$. Then $\psi$ is an embedding of $F$ which preserves the colors: If $e \in E(F)$ is mapped by $\psi$ to $f \in E(G)$, then the vertex of color $j$ in $e$ is mapped to the vertex of color $j$ in $f$ for every $j \in [r]$. We will sometimes use this language. 

We need one more piece of notation. For a hypergraph $G$, let $\nu(G)$ denote the matching number of $G$ (i.e., the size of a largest matching in $G$), and let $\tau(G)$ denote the vertex-cover number (i.e., the smallest size of a set $S \subseteq V(G)$ which intersects every edge). If $G$ is $k$-uniform then $\tau(G) \leq k \cdot \nu(G)$. 

\begin{definition}[$L_{x,j}$]
    Let $G$ be a directed $r$-graph,  
    $x \in V(G)$ and $j \in [r]$. We denote by  $L_{x,j}(G)$ the collection of all 
    $(r-1)$-tuples 
    $(x_1,\dots,x_{j-1},x_{j+1},\dots,x_r) \in 
    (V(G) \setminus \{x\})^{r-1}$ such that
    $$
    (x_1,\dots,x_{j-1},x,x_{j+1},\dots,x_r) \in E(G).
    $$
\end{definition}

Namely, we can think of $L_{x,j}(G)$ as the link of the vertex $x$ in the color $j$; this is the set of all $(r-1)$-tuples which, after adding $x$, can be ordered to give an edge of $G$ in which $x$ is in position $j$. 

\begin{lemma}\label{lem:vertex whose link has small matching number}
Let $t \geq 1$, let $G$ be a directed $r$-graph with $E(G) \neq \emptyset$, and suppose that for every 
$x \in V(G)$ and $j \in [r]$ with $L_{x,j}(G) \neq \emptyset$, it holds that $\nu(L_{x,j}(G)) \geq t$. Then for every hypertree $T$ with $v(T) \leq t$ and for every $r$-partition $\phi$ of $T$, there exists an embedding of $(T,\phi)$ into $G$. 
\end{lemma}
\begin{proof}
    If $e(T) = 0$ (and hence $v(T) = 1$) then the assertion is trivial, so suppose that 
    $e(T) \geq 1$.
    Order the edges of $T$ as $e_1,\dots,e_k$, where $|e_i \cap (e_1 \cup \dots \cup e_{i-1})| = 1$ for every $2 \leq i \leq k$. We will find edges $f_1,\dots,f_k \in E(G)$ and an embedding $\psi$ of $(T,\phi)$ into $G$ mapping $e_i$ to $f_i$ for every $i \in [k]$. We find $f_1,\dots,f_k$ one by one. First, take an arbitrary $f_1 \in E(G)$, and map $e_1$ to $f_1$ in a color-preserving manner (as discussed following Definition \ref{def:embedding of r-colored tree}). Now, let $2 \leq i \leq k$, and suppose that we already found $f_1,\dots,f_{i-1}$. Let $v$ be the unique vertex in 
    $e_i \cap (e_1 \cup \dots \cup e_{i-1})$, and let
    $1 \leq h \leq i-1$ such that $v \in e_h$. Put
    $x = \psi(v)$. (Note that $\psi(v)$ is already defined because $v \in e_h$). 
    Let $j := \phi(v)$; so $x$ has color $j$ in the edge $f_h$ (i.e., if $f_h = (x_1,\dots,x_r)$ then $x = x_j$). 
    Note that $L_{x,j}(G) \neq \emptyset$ (because $f_h$ gives rise to a member of $L_{x,j}(G)$).
    Hence, by assumption,
    $\nu(L_{x,j}(G)) \geq t$. Since $v(T) \leq t$, we have $|f_1 \cup \dots \cup f_{i-1}| < t$. Hence, there exists $(x_1,\dots,x_{j-1},x_{j+1},x_r) \in L_{x,j}(G)$ which is disjoint from 
    $f_1 \cup \dots \cup f_{i-1}$. 
    Now take $f_i := (x_1,\dots,x_{j-1},x,x_{j+1},\dots,x_r) \in E(G)$. We can then extend $\psi$ to $e_i$ by mapping $e_i$ to $f_i$ in a color-preserving manner (in particular, this is consistent with $\psi(v) = x$). This completes the induction step and the proof.
\end{proof}

Finally, we use the above to show that if a directed $r$-graph $G$ admits no embeddings of a given $r$-partitioned tree $(T,\phi)$, then one can cover the edges of $G$ with a sparse (2-uniform) digraph $D$; the measure of sparsity is the maximum out-degree $\Delta^+(D)$ of $D$. 

\begin{lemma}[Directed-pair cover]\label{lem:pair cover}
Let $T$ be an $r$-uniform hypertree with 
$e(T) \geq 1$, and let $\phi$ be an $r$-partition of $T$.
Let $G$ be a directed $r$-graph, and suppose that there is no embedding of $(T,\phi)$ into $G$.  
Then there is a digraph $D$ on $V(G)$ such that:
\begin{enumerate}
    \item $\Delta^+(D) \leq r(r-1)(v(T)-1)$.
    \item For every $e \in E(G)$, there exists an arc $(x,y) \in D$ such that $x,y \in e$.  
\end{enumerate}
\end{lemma}

\begin{proof}
We will construct $D$ by running the following process. Initially, set $E(D) := \emptyset$ and 
$\mathcal{E} := E(G)$. We will update $D$ and $\mathcal{E}$ as the process continues. 
Set $t := v(T)$.
We repeat the following:

As long as $\mathcal{E} \neq \emptyset$, do:
\begin{enumerate}
    \item By Lemma \ref{lem:vertex whose link has small matching number}, applied to the directed $r$-graph $\mathcal{G} := (V(G),\mathcal{E})$, there exists $x \in V(G)$ and $j \in [r]$ such that $L_{x,j}(\mathcal{G}) \neq \emptyset$ and $\nu(L_{x,j}(\mathcal{G})) \leq t-1$. This means that $\tau(L_{x,j}(\mathcal{G})) \leq (r-1)(t-1)$ (as $L_{x,j}$ is $(r-1)$-uniform). 
    \item Let $S$ be a vertex cover of 
    $L_{x,j}(\mathcal{G})$ with $|S| \leq (r-1)(t-1)$. 
    \item For each $y \in S$, add the arc $(x,y)$ to $D$.
    \item For every 
    $(x_1,\dots,x_{j-1},x_{j+1},\dots,x_r) \in 
    L_{x,j}(\mathcal{G})$, remove 
    $(x_1,\dots,x_{j-1},x,x_{j+1},\dots,x_r)$ from \nolinebreak $\mathcal{E}$.
\end{enumerate}


\noindent
Since the vertex $x$ chosen in Item 1 satisfies $L_{x,j}(\mathcal{G}) \neq \emptyset$, at least one edge is deleted in Item 4. Hence, this process indeed exhausts the entire edge-set of $G$, ending with $\mathcal{E}$ being empty. Also, observe that if 
$e = (x_1,\dots,x_{j-1},x,x_{j+1},\dots,x_r)$ is removed in Item 4, then 
$e' := \{x_1,\dots,x_{j-1},x_{j+1},\dots,x_r\}$ intersects the vertex cover $S$ selected in Item 2. Now, letting $y \in e' \cap S$, we have that
$(x,y) \in E(D)$ and $x,y \in e$. This shows that the final digraph $D$ satisfies the assertion of Item 2 in the lemma. It remains to show that Item (1) in the lemma holds. Note that if at a given step, the vertex and color considered by the algorithm (in Item 1) are $(x,j)$, then after this step we have 
$L_{x,j}(\mathcal{G}) = \emptyset$, and so the pair $(x,j)$ will not be considered again. Thus, each $x \in V(G)$ is considered at most $r$ times, i.e., at most once for each color $j \in [r]$. Also, at each step where $x$ is considered, we add at most 
$(r-1)(t-1)$ outgoing edges at $x$ (since 
$|S| \leq (r-1)(t-1)$). Hence, at the end of the process we have $d_D^+(x) \leq r(r-1)(t-1)$, as required. This completes the proof. 
\end{proof}

\subsection{Weak hypergraph regularity and approximation}

At some point in the proof of the ``if" direction of Theorem \ref{thm:main}, we will define certain auxiliary $r$-partite $r$-graphs $R$ (in fact, we will have one such $r$-graph for each component of the hyperforest $H[V_1]$). The vertex sets of these $r$-graphs $R$ will represent certain tuples of vertices in the host hypergraph $G$, and the hypergraph relation of each $R$ will correspond to a certain property of the union of the corresponding tuples. We will also have a relation between vertices of $G$ and tuples represented by $V(R)$, which will be defined in terms of the existence of certain edges between a vertex of $G$ and a tuple corresponding to a vertex of $R$. Given this setup, the proof proceeds by coloring $V(G)$ by a bounded number of colors such that vertices in the same color class behave similarly with respect to all of these relations. 
This is captured by the following lemma. 

\begin{lemma}\label{lem:regularity lemma approximation}
For all $r\ge2$ and $0<\zeta<1$, there exists 
$K = K(r,\zeta)$ such that the following holds.
Let $R$ be an $r$-partite $r$-graph with parts $A_1,\ldots,A_r$.
Let $V$ be a finite set, and for each 
$x \in V$, let subsets
$B_j(x)\subseteq A_j$ for $j \in [r]$ be given.
Define the function $h : V^r \to \mathbb{R}$ by
\begin{equation}\label{eq:definition of h, approximation lemma}
h(x_1,\ldots,x_r)
= 
\frac{e_R(B_1(x_1),\dots,B_r(x_r))}{\prod_{j=1}^r|A_j|}.
\end{equation}
Then there is a partition 
$V = V_1 \cup \dots \cup V_K$ such that 
for every $1 \leq k \leq K$ and all $($not necessarily distinct$)$
$x_1,\dots,x_r,y_1,\dots,y_r \in V_k$, it holds that
\[
|h(x_1,\ldots,x_r)-h(y_1,\dots,y_r)|\le\zeta.
\]
\end{lemma}

The proof of Lemma \ref{lem:regularity lemma approximation} uses a hypergraph version of the Frieze-Kannan regularity lemma, which we now recall. 
The {\em density} of an $r$-partite $r$-graph $R$ with parts $A_1,\dots,A_r$ is defined as 
$d(A_1,\dots,A_r) := 
\frac{e(R)}{\prod_{i=1}^r |A_i|}$.

\begin{theorem}[Hypergraph Frieze-Kannan regularity lemma, \cite{FriezeKannan}]\label{thm:Frieze-Kannan}
For every $r \geq 2$ and $\varepsilon > 0$, there exists $T = T(r,\varepsilon)$ such that the following holds.
Let $R$ be an $r$-partite $r$-graph with parts $A_1,\dots,A_r$. Then there exist partitions $\mathcal{P}_1,\dots,\mathcal{P}_r$ of $A_1,\dots,A_r$, respectively, of size at most $T$, 
such that for all sets $B_1 \subseteq A_1,\dots,B_r \subseteq A_r$, it holds that
$$
\left| e_R(B_1,\dots,B_r) -  
\sum_{P_1 \in \mathcal{P}_1,\dots,P_r \in \mathcal{P}_r} d(P_1,\dots,P_r) \cdot 
\prod_{j=1}^r |B_j \cap P_j| \right| 
\leq \varepsilon \prod_{j=1}^r |A_j| .
$$
\end{theorem}
\noindent
For a proof of Theorem \ref{thm:Frieze-Kannan}, see \cite[Section 6]{FriezeKannan}.

\begin{proof}[Proof of Lemma \ref{lem:regularity lemma approximation}]
Set $\varepsilon := \frac{\zeta}{3}$. 
Apply Theorem \ref{thm:Frieze-Kannan} with parameter $\varepsilon$ to obtain partitions $\mathcal{P}_1,\dots,\mathcal{P}_r$ of $A_1,\dots,A_r$, respectively, satisfying the conclusion of Theorem \ref{thm:Frieze-Kannan}. For each $x \in V$, $j \in [r]$ and 
$P_j \in \mathcal{P}_j$, set $\lambda_j(x,P_j)$ to be the integer multiple of $\frac{\varepsilon}{r}$ closest to $\frac{|B_j(x) \cap P_j|}{|P_j|}$, 
or 1 if this integer multiple is larger than 1.
Clearly, $\lambda_j(x,P_j) \in [0,1]$.
Let $\lambda(x)$ be the vector
$$
\lambda(x) = (\lambda_j(x,P_j) : j \in [r], P_j \in \mathcal{P}_j).
$$
Now let $x_1,\dots,x_r,y_1,\dots,y_r \in V$, and suppose that $\lambda(x_1) = \dots = \lambda(x_r) = \lambda(y_1) = \dots = \lambda(y_r)$. 
\nolinebreak Then
\begin{align*}
&|h(x_1,\dots,x_r) - h(y_1,\dots,y_r)| = 
\frac{1}{\prod_{j=1}^r |A_j|} \cdot 
\Big| 
e_R(B_1(x_1),\dots,B_r(x_r)) - 
e_R(B_1(y_1),\dots,B_r(y_r))
\Big| 
\\ &\leq
\sum_{P_1 \in \mathcal{P}_1,\dots,P_r \in \mathcal{P}_r} 
\frac{\prod_{j=1}^r |P_j|}{\prod_{j=1}^r |A_j|} \cdot
d(P_1,\dots,P_r) \cdot 
\left| \prod_{j=1}^r \frac{|B_j(x_j) \cap P_j|}{|P_j|} - 
\prod_{j=1}^r \frac{|B_j(y_j) \cap P_j|}{|P_j|} \right| + 2\varepsilon 
\\ &\leq 
\varepsilon \cdot 
\left( \sum_{P_1 \in \mathcal{P}_1,\dots,P_r \in \mathcal{P}_r} 
\frac{\prod_{j=1}^r |P_j|}{\prod_{j=1}^r |A_j|} \right) + 2\varepsilon
= 3\varepsilon = \zeta.
\end{align*}
Here, the first inequality uses the guarantees of Theorem \ref{thm:Frieze-Kannan} and the triangle inequality. Also, the second inequality uses the fact that 
$\big| \frac{|B_j(x_j) \cap P_j|}{|P_j|} - \frac{|B_j(y_j) \cap P_j|}{|P_j|} \big| \leq \frac{\varepsilon}{r}$ for all $j \in [r]$ (as $\lambda_j(x_j,P_j) = \lambda_j(y_j,P_j)$) and 
$d(P_1,\dots,P_r) \leq 1$, as well as the fact that if numbers $p_1,\dots,p_r,q_1,\dots,q_r \in [0,1]$ satisfy $|p_j - q_j| \leq \delta$ for all $j \in [r]$, then 
$\left| \prod_{j=1}^r p_j - \prod_{j=1}^r q_j \right| \leq r\delta$.\footnote{Indeed, 
$\prod_{j=1}^r p_j - \prod_{j=1}^r q_j = 
\sum_{j = 1}^r (p_j-q_j) \prod_{i = 1}^{j-1} q_i \prod_{i = j+1}^r p_i$, so by the triangle inequality we have 
$\left| \prod_{j=1}^r p_j - \prod_{j=1}^r q_j \right| \leq \sum_{j=1}^r |p_j - q_j| \leq r\delta$.}

Now, group the elements of $V$ into classes according to their $\lambda$-value. Let $V_1,\dots,V_k$ denote these classes. We just saw that if $x_1,\dots,x_r,y_1,\dots,y_r$ belong to the same class then 
$|h(x_1,\ldots,x_r)-h(y_1,\dots,y_r)|\le\zeta$. The number of choices for the vector $\lambda = \lambda(x)$ is at most 
$$
\left( \frac{r}{\varepsilon}+2 \right)^{|\mathcal{P}_1| + \dots + |\mathcal{P}_r|} \leq 
\left( \frac{4r}{\zeta}+2 \right)^{rT} =: K,
$$
depending only on $r$ and $\zeta$. This completes the proof. 
\end{proof}

\section{Chromatic threshold 0}\label{sec:upper bound}
In this section we prove the ``if" direction of Theorem \ref{thm:main}. Let $H$ be an MTN $r$-partite $r$-graph. Let $V_1,\dots,V_r$, $T_1,\dots,T_m$, $\phi_1,\dots,\phi_m$ and 
$c(v) = (c_1(v),\dots,c_m(v)) \in [r]^m$ for 
$v \in V_2 \cup \dots \cup V_r$ be as in Definition \ref{def:charac}. Thus, $T_1,\dots,T_m$ are the components of the hyperforest $H[V_1]$;
$\phi_i$ is an $r$-partition of $T_i$;
every edge of $H$ is contained in $H[V_1]$ or belongs to $E(V_1,\dots,V_r)$; and every $v \in V_2 \cup \dots \cup V_r$ only has neighbors of color $c_i(v)$ in $T_i$ (in the sense that if there is an edge of $H$ containing $v$ and a vertex $u \in V(T_i)$, then $\phi_i(u) = c_i(v)$).
For convenience, we will assume that $V_2,\dots,V_r$ are non-empty and that $e(T_i) \geq 1$ for each $i \in [m]$. The former can be guaranteed by adding isolated vertices, and the latter by adding an edge to $T_i$ whose new vertices participate in no edges of type $E(V_1,\dots,V_r)$. This preserves MTN $r$-partiteness. 

Our goal is to show that for every 
$\gamma > 0$, there exists $C = C(\gamma)$ such that every $H$-free $r$-graph $G$ with $n$ vertices and $\delta(G) \geq \gamma n^{r-1}$ satisfies $\chi(G) \leq C$. We fix $\gamma$ and $G$ from now on. The constant $C = C(\gamma)$ will be chosen later.

We now introduce the main definitions of the proof. 
Let $\mathbf{A}$ denote the set of all functions 
$\bm{\alpha} : 
V_2 \cup \dots \cup V_r \rightarrow V(G)$; note that $\bm{\alpha}$ need not be injective.
For an $r$-tuple
$\bm{x} = (x_1,\dots,x_r) \in V(G)^r$ and for 
$\bm{\alpha} \in \bm{A}$, suppose that we would like to use $\bm{x}$ and $\bm{\alpha}$ in an embedding of $H$ into $G$, where $\bm{x}$ plays the role of some edge $e \in E(T_i)$ (for some $i \in [m]$). Furthermore, ordering $e$ as 
$e = (v_1,\dots,v_r)$ where $\phi_i(v_j) = j$ for $j \in [r]$, suppose that we would like to map $v_j$ to the vertex $x_j$ for every $j \in [r]$. This introduces constraints on the edges (in $G$) between $\bm{x}$ and $\mathrm{Im}(\bm{\alpha})$, because $H$ may have edges in $E(V(T_i),V_2,\dots,V_r)$. We say that $\bm{x}$ is {\em $i$-compatible} with $\bm{\alpha}$ if all of these constraints are satisfied:

\begin{definition}[$i$-compatible, $\mathcal{C}_i(\bm{x})$]\label{def:compatible}
    \hfill
    \begin{itemize}
        \item For $i \in [m]$, $j \in [r]$ and 
        $\bm{\alpha} \in \bm{A}$, we say that a vertex
        $x \in V(G)$ is {\em $(i,j)$-compatible} with $\bm{\alpha}$ if the following holds. Let 
        $e \in E_H(V(T_i),V_2,\dots,V_r)$, let 
        $v_k$ be the unique vertex of $e$ in $V_k$ for $1 \leq k \leq r$, and suppose that $\phi_i(v_1) = j$. Then 
        $\{x\} \cup 
        \{\bm{\alpha}(v_k) : 2 \leq k \leq r\} \in E(G)$.\footnote{Namely, $x$ is $(i,j)$-compatible with $\bm{\alpha}$ if $x$ can be used as the image of a vertex of $T_i$ having color $j$ under $\phi_i$, in an embedding of $H$ in which $\bm{\alpha}$ is the embedding of $V_2 \cup \dots \cup V_r$.}
        \item Let $\bm{x} = (x_1,\dots,x_r) \in V(G)^r$, let $i \in [m]$, and let $\bm{\alpha} \in \bm{A}$. We say that $\bm{x}$ is {\em $i$-compatible} with $\bm{\alpha}$ if $x_j$ is $(i,j)$-compatible with $\bm{\alpha}$ for every $j \in [r]$.
        We denote by $\mathcal{C}_i(\bm{x})$ the set of all $\bm{\alpha} \in \bm{A}$ such that $\bm{x}$ is $i$-compatible with $\bm{\alpha}$. 
    \end{itemize}
\end{definition}

For a given $\bm{\alpha} \in \bm{A}$ and $i \in [m]$, the next definition considers the possibility of embedding $T_i$ into $G$ so that together with $\bm{\alpha}$, we obtain an embedding of 
$H[V(T_i) \cup V_2 \cup \dots \cup V_r]$ into $G$. We will use the following immediate observation: 
For an {\em injective} $\bm{\alpha} \in \bm{A}$, suppose that we can embed $T_1,\dots,T_m$ one by one into $G$ such that the embedding of $T_i$ does not use any of the previously embedded vertices (i.e., the vertices in $\mathrm{Im}(\bm{\alpha})$ and those playing the roles of $T_1,\dots,T_{i-1}$), and such that all edges used in the embedding of $T_i$ are $i$-compatible with $\bm{\alpha}$. Then this gives a copy of $H$ in $G$ (here we use the fact that every edge of $H$ is inside $H[V_1]$ or in $E_H(V_1,\dots,V_r)$). As $G$ is $H$-free, this embedding process must fail, and we will record the $i \in [m]$ such that the process fails at embedding $T_i$. This leads to the following definition:

\begin{definition}[$i$-bad]\label{def:i-bad}
    Let $\bm{\alpha} \in \bm{A}$ and let $i \in [m]$. We say that $\bm{\alpha}$ is {\em $i$-bad} if there exists a set $Z \subseteq V(G)$ with 
    $|Z| \leq |V_1|$, such that there is {\bf no} embedding $\psi : T_i \rightarrow G$ satisfying the following:
    \begin{enumerate}
        \item 
        $\mathrm{Im}(\psi) \cap 
        (\mathrm{Im}(\bm{\alpha}) \cup Z) = \emptyset$.
        \item For every $v \in V(T_i)$, letting $j := \phi_i(v)$, we have that $\psi(v)$ is $(i,j)$-compatible with $\bm{\alpha}$.
    \end{enumerate}
\end{definition}

\noindent
As alluded to above, every injective $\bm{\alpha} \in \bm{A}$ is $i$-bad for some $i \in [m]$.
\begin{claim}\label{claim:i-bad}
    For every injective $\bm{\alpha} \in \bm{A}$ there exists $i \in [m]$ such that $\bm{\alpha}$ is $i$-bad.
\end{claim}
\begin{proof}
We show that otherwise, $G$ contains a copy of $H$. To that end, we find embeddings $\psi_i$ of $T_i$ into $G$ for $i = 1,\dots,m$. When embedding $T_i$, take 
$Z := 
\mathrm{Im}(\psi_1) \cup \dots \cup \mathrm{Im}(\psi_{i-1})$. 
Clearly, $|Z| \leq |V_1|$. As $\bm{\alpha}$ is not $i$-bad, there exists an embedding 
$\psi_i : T_i \rightarrow G$ satisfying Items 1-2 in Definition \ref{def:i-bad}. At the end, we get an (injective) embedding $\psi := \psi_1 \cup \dots \cup \psi_m$ of $H[V_1]$ into $G$ such that 
$\mathrm{Im}(\psi) \cap \mathrm{Im}(\bm{\alpha}) = \emptyset$ and such that for every $i \in [m], j \in [r]$ and every vertex $v \in V(T_i)$ with 
$\phi_i(v) = j$, it holds that $\psi(v)$ is $(i,j)$-compatible with $\bm{\alpha}$. As $\bm{\alpha}$ is injective, this gives a copy of $H$, as required.
\end{proof}

We now define sets $\mathcal{B}_1,\dots,\mathcal{B}_m$ as follows.
From now on, for each injective 
$\bm{\alpha} \in \bm{A}$, we choose an $i \in [m]$ such that $\bm{\alpha}$ is $i$-bad and place $\bm{\alpha}$ in $\mathcal{B}_i$. Thus, $\mathcal{B}_1,\dots,\mathcal{B}_m$ are pairwise-disjoint and their union contains all injective maps 
$\bm{\alpha} \in \bm{A}$.

Finally, the following is the last key definition that we need for the proof: For an $r$-tuple of vertices
$\bm{x} = (x_1,\dots,x_r) \in V(G)^r$, define
\begin{equation}\label{eq:definition of h}
\mathfrak{h}(\bm{x}) := 
\frac{1}{n^{|V_2| + \dots + |V_r|}} \cdot
\sum_{i=1}^m |\mathcal{C}_i(\bm{x}) \cap \mathcal{B}_i |.
\end{equation}

Here, the normalization by 
$n^{|V_2| + \dots + |V_r|}$ is appropriate, since both sets 
$\mathcal{C}_i(\bm{x})$ and $\mathcal{B}_i$ are subsets of $\bm{A}$, which has size 
$n^{|V_2| + \dots + |V_r|}$. As we shall see, the function $\mathfrak{h}$ has several crucial properties which allow the proof to go through. More precisely, we will conclude the proof by combining the following three claims:

\begin{claim}\label{lem:diagonal}
There exists $\zeta = \zeta(H,\gamma) > 0$ such that if $n$ is large enough, then 
$\mathfrak{h}(x,\dots,x) > 2\zeta$ for every 
$x \in V(G)$.
\end{claim}

\begin{claim}\label{lem:comparison}
For every $0<\zeta<1$, there exists $K = K(H,\zeta)$ and a $K$-coloring $\sigma$ of $V(G)$, such that if $x_1,\dots,x_r,y_1,\dots,y_r$ are in the same color class of $\sigma$ then
$|\mathfrak{h}(x_1,\ldots,x_r)-
\mathfrak{h}(y_1,\ldots,y_r)|\le\zeta$.
\end{claim}

\begin{claim}\label{lem:digraph degeneracy coloring}
For every $0<\zeta<1$, there exists $L = L(H,\zeta)$ and an $L$-coloring $\tau$ of $V(G)$, such that if $x_1,\dots,x_r$ have the same color under $\tau$ and $\{x_1,\dots,x_r\} \in E(G)$, then 
$\mathfrak{h}(x_1,\dots,x_r) \leq \zeta$. 
\end{claim}

Observe that Claims \ref{lem:diagonal}-\ref{lem:digraph degeneracy coloring} complete the proof. Indeed, let $\zeta = \zeta(H,\gamma)$ be given by Claim \ref{lem:diagonal}, and let 
$K = K(H,\zeta)$ and $L = L(H,\zeta)$ be given by Claims \ref{lem:comparison} and 
\ref{lem:digraph degeneracy coloring}, respectively. Let $\sigma,\tau$ be the two colorings given by these claims, and consider the product coloring 
$x \mapsto (\sigma(x),\tau(x))$. We claim that this is a proper coloring of $G$. Indeed, suppose by contradiction that there exists $\{x_1,\dots,x_r\} \in E(G)$ which is monochromatic under this coloring. Then $\mathfrak{h}(x_1,\dots,x_r) \leq \zeta$ by Claim \ref{lem:digraph degeneracy coloring}. Also, 
taking $y_i := x_1$ for $i \in [r]$, we get that
$|\mathfrak{h}(x_1,\ldots,x_r)-
\mathfrak{h}(x_1,\ldots,x_1)| \leq \zeta$ by Claim \ref{lem:comparison}. However, this means that 
$\mathfrak{h}(x_1,\ldots,x_1) \leq 2\zeta$, contradicting Claim \ref{lem:diagonal}.

It remains to prove Claims 
\ref{lem:diagonal}-\ref{lem:digraph degeneracy coloring}. 

\begin{proof}[Proof of Claim \ref{lem:diagonal}]
We show that taking 
$\zeta := \frac{1}{4}\gamma^{|V_2| \cdots |V_r|}$ suffices. 
Fix any $x \in V(G)$. First we prove that
\begin{equation}\label{eq:C(x,...,x)}
\begin{split}
\text{There exist at} &\text{ least 
$4\zeta n^{|V_2| + \dots + |V_r|}$ functions
$\bm{\alpha} \in \bm{A}$ which belong} \\ &\text{to $\mathcal{C}_i(x,\dots,x)$ for every $i \in [m]$.}
\end{split}
\end{equation}
Indeed, observe that if $\bm{\alpha} \in \bm{A}$ is such that $\{x,\bm{\alpha}(v_2),\dots,\bm{\alpha}(v_r)\} \in E(G)$ for every 
$(v_2,\dots,v_r) \in V_2 \times \dots \times V_r$, then $x$ is $(i,j)$-compatible with $\bm{\alpha}$ for all $i \in [m]$ and $j \in [r]$ (simply because every possible edge of the form 
$\{x\} \cup \{\bm{\alpha}(v_k) : 2 \leq k \leq r\}$ is present in $G$), and therefore
$\bm{\alpha} \in \mathcal{C}_i(x,\dots,x)$ for all $i \in [m]$. 
Thus, to prove \eqref{eq:C(x,...,x)}, it suffices to count homomorphic images of 
$\mathcal{K} := K^{(r-1)}_{|V_2|,\dots,|V_r|}$ in the link $L_G(x)$ of $x$, which is defined as the hypergraph with edge-set 
$$
\{e \setminus \{x\} : e \in E(G), x \in e\}.
$$
By assumption, $d_G(x) \geq \gamma n^{r-1}$. Hence, by Lemma \ref{lem:kst}, the number of homomorphisms from $\mathcal{K}$ to $L_G(x)$ is at least 
$$
\gamma^{|V_2| \cdots |V_r|} n^{|V_2| + \dots + |V_r|} = 4\zeta n^{|V_2| + \dots + |V_r|}.
$$
This proves \eqref{eq:C(x,...,x)}.

The number of non-injective $\bm{\alpha} \in \bm{A}$ is $o(n^{|V_2| + \dots + |V_r|})$, so if $n$ is large enough then there are at least 
$3\zeta n^{|V_2| + \dots + |V_r|}$ injective 
$\bm{\alpha} \in \bm{A}$ which belong to $\mathcal{C}_i(x,\dots,x)$ for every $i \in [m]$. 
On the other hand, as we saw above, for every injective $\bm{\alpha} \in \bm{A}$ there exists $i \in [m]$ such that $\bm{\alpha} \in \mathcal{B}_i$. That means that all of these injective $\bm{\alpha}$ are counted by the sum 
$\sum_{i=1}^m |\mathcal{C}_i(x,\dots,x) \cap \mathcal{B}_i |$ in the definition of 
$\mathfrak{h}(x,\dots,x)$. This shows that 
$\mathfrak{h}(x,\dots,x) \geq 3\zeta > 2\zeta$, as required.
\end{proof}

\begin{proof}[Proof of Claim \ref{lem:digraph degeneracy coloring}]
Let us give an overview of the proof. 
An {\em ordered edge} is simply an $r$-tuple $(x_1,\dots,x_r)$ such that $\{x_1,\dots,x_r\} \in E(G)$.
For each $i \in [m]$ and 
$\bm{\alpha} \in \mathcal{B}_i$, we will consider the set of all ordered edges $(x_1,\dots,x_r)$ which are $i$-compatible with $\bm{\alpha}$, giving a directed $r$-graph $G_{i,\bm{\alpha}}$. The definition of $\mathcal{B}_i$ implies that after removing a vertex-set $Z$ with $|Z| \leq |V_1|$, the remaining $G_{i,\bm{\alpha}}$ has no embeddings of $(T_i,\phi_i)$ (as in Definition \ref{def:embedding of r-colored tree}). This allows us to apply Lemma 
\ref{lem:pair cover} to obtain a digraph $D_{i,\bm{\alpha}}$ with small out-degrees whose arcs ``cover" the edges in $G_{i,\bm{\alpha}}$. We will then consider a digraph $D$ of ``heavy arcs", i.e., arcs which belong to many of the digraphs $D_{i,\bm{\alpha}}$. We will show that the arcs of $D$ cover all edges $\bm{x}$ of $G$ with 
$\mathfrak{h}(\bm{x}) \geq \zeta$, and furthermore that the underlying undirected graph of $D$ has small degeneracy (which will follow from the bound on the out-degrees of the digraphs $D_{i,\bm{\alpha}}$). This will imply that $D$ has small chromatic number, and a proper coloring of $D$ will give the required coloring $\tau$ from the statement of Claim \ref{lem:digraph degeneracy coloring}. The details follow.

Fix any $i \in [m]$ and 
$\bm{\alpha} \in \mathcal{B}_i$. By the definition of $i$-badness, there exists $Z_{i,\bm{\alpha}} \subseteq V(G)$ with $|Z_{i,\bm{\alpha}}| \leq |V_1|$ such that there is no embedding $\psi : T_i \rightarrow G$ satisfying Items 1-2 in Definition \ref{def:i-bad}. Let $G_{i,\bm{\alpha}}$ be the directed $r$-graph on $V(G)$ whose edges are all ordered edges $(x_1,\dots,x_r)$ of $G$ which are 
$i$-compatible with $\bm{\alpha}$ (see Definition \ref{def:compatible}). Also, let $G'_{i,\bm{\alpha}}$ be obtained from $G_{i,\bm{\alpha}}$ by deleting the vertices in
$\mathrm{Im}(\bm{\alpha}) \cup Z_{i,\bm{\alpha}}$. Observe that there is no embedding of the 
$r$-partitioned hypertree $(T_i,\phi_i)$ into $G'_{i,\bm{\alpha}}$ (see Definition \ref{def:embedding of r-colored tree} for the definition of such an embedding). Indeed, such an embedding $\psi$ would satisfy Items 1-2 of Definition \ref{def:i-bad}. 
Hence, by Lemma \ref{lem:pair cover}, there exists a digraph $D'_{i,\bm{\alpha}}$ on $V(G'_{i,\bm{\alpha}})$ such that 
$\Delta^+(D'_{i,\bm{\alpha}}) \leq r(r-1)(v(T_i)-1)$, and every edge
$e \in E(G'_{i,\bm{\alpha}})$ contains two vertices $x,y$ such that $(x,y) \in E(D'_{i,\bm{\alpha}})$. Let $D_{i,\bm{\alpha}}$ be obtained from $D'_{i,\bm{\alpha}}$ by adding back the vertices 
$\mathrm{Im}(\bm{\alpha}) \cup Z_{i,\bm{\alpha}} $ and adding an arc $(x,y)$ for every $x \in V(G)$ and 
$y \in \mathrm{Im}(\bm{\alpha}) \cup Z_{i,\bm{\alpha}} $. This increases the out-degrees by at most 
$|\mathrm{Im}(\bm{\alpha}) \cup Z_{i,\bm{\alpha}}| \leq v(H)$, and so, 
\begin{equation}\label{eq:Delta^+(D_alpha)}
\Delta^+(D_{i,\bm{\alpha}}) \leq r(r-1)(v(T_i)-1) + v(H) \leq r^2 \cdot v(H).
\end{equation}
Next, we observe the following:
\begin{equation}\label{eq:pair-cover of G_alpha}
\text{For every $e \in G_{i,\bm{\alpha}}$, there exists an arc $(x,y) \in E(D_{i,\bm{\alpha}})$ with 
$x,y \in e$.}
\end{equation}
Indeed, if $e$ is disjoint from 
$\mathrm{Im}(\bm{\alpha}) \cup Z_{i,\bm{\alpha}}$ then $e \in E(G'_{\bm{i,\alpha}})$ and so this holds by the choice of $D'_{\bm{i,\alpha}}$, and if $e$ intersects this set then this holds by the definition of $D_{\bm{i,\alpha}}$ (since we added as arcs all pairs which go into 
$\mathrm{Im}(\bm{\alpha}) \cup Z_{i,\bm{\alpha}}$).

Next, fix any ordered edge $\bm{x} = (x_1,\dots,x_r)$ of $G$, and consider the sum 
$\sum_{i=1}^m |\mathcal{C}_i(\bm{x}) \cap \mathcal{B}_i|$ appearing in the definition of $\mathfrak{h}(\bm{x})$ (see \eqref{eq:definition of h}). Observe that for $i \in [m]$ and 
$\bm{\alpha} \in 
\mathcal{C}_i(\bm{x}) \cap \mathcal{B}_i$, it holds that $\bm{x} \in E(G_{i,\bm{\alpha}})$. (Indeed, 
$G_{i,\bm{\alpha}}$ is defined precisely when $\bm{\alpha} \in \mathcal{B}_i$, and $\bm{\alpha} \in \mathcal{C}_i(\bm{x})$ exactly means, by definition, that $\bm{x}$ is $i$-compatible with $\bm{\alpha}$.)
Hence, by \eqref{eq:pair-cover of G_alpha}
\begin{equation}\label{eq:h double counting}
\sum_{i=1}^m |\mathcal{C}_i(\bm{x}) \cap \mathcal{B}_i| \leq 
\sum_{i = 1}^m \sum_{\bm{\alpha} \in \mathcal{B}_i} \; 
\sum_{1 \leq j \neq k \leq r} \; 
\mathds{1}[(x_j,x_k) \in E(D_{i,\bm{\alpha}})].  
\end{equation}
Indeed, we saw that if $(i,\bm{\alpha})$ is counted by the LHS of \eqref{eq:h double counting}, then $(i,\bm{\alpha})$ is also counted by the RHS, because some two vertices of $\bm{x} = (x_1,\dots,x_r)$ form an arc of $D_{i,\bm{\alpha}}$.
Now, for each pair of distinct vertices 
$x,y \in V(G)$, put
$$
w(x,y) := 
\frac{1}{n^{|V_2| + \dots + |V_r|}} \cdot 
\sum_{i = 1}^m \sum_{\bm{\alpha} \in \mathcal{B}_i} 
\mathds{1}[(x,y) \in E(D_{i,\bm{\alpha}})].
$$
It follows from \eqref{eq:h double counting} and the definition of $\mathfrak{h}$ that 
\begin{equation}\label{eq:h arc-bound}
\mathfrak{h}(x_1,\dots,x_r) \leq 
\sum_{1 \leq j \neq k \leq r} w(x_j,x_k)
\end{equation}
for every ordered edge $\bm{x} = (x_1,\dots,x_r)$ of $G$. 

Next, set $\theta := \frac{\zeta}{r(r-1)}$, and let $D$ be the digraph on $G$ whose arcs are all pairs of distinct vertices $(x,y)$ with $w(x,y) \geq \theta$. We claim that 
$\Delta^+(D) \leq d := 
\lceil \frac{r^2 \cdot v(H)}{\theta} \rceil$. Indeed, by the definition of $w(x,y)$, we have for every $x \in V(G)$ that
$$
\sum_{y \in V(G) \setminus \{x\}} w(x,y) =  
\frac{1}{n^{|V_2| + \dots + |V_r|}} \cdot
\sum_{i = 1}^m \sum_{\bm{\alpha} \in \mathcal{B}_i} 
d^+_{D_{i,\bm{\alpha}}}(x) \leq r^2 \cdot v(H),
$$
using \eqref{eq:Delta^+(D_alpha)} and that 
$\sum_{i=1}^m |\mathcal{B}_i| \leq 
|\bm{A}| = n^{|V_2| + \dots + |V_r|}$, as $\mathcal{B}_1,\dots,\mathcal{B}_m$ are pairwise-disjoint. It follows that the number of 
$y \in V(G) \setminus \{x\}$ for which 
$w(x,y) \geq \theta$ is at most 
$\frac{r^2 \cdot v(H)}{\theta} \leq d$. This proves our claim that $\Delta^+(D) \leq d$. 

In turn, the above means that the underlying undirected graph $J$ of $D$ is $2d$-degenerate. Indeed, for every $X \subseteq V(J) = V(G)$, it holds that $e_J(X) \leq e_D(X) \leq |X| \cdot \Delta^+(D) \leq |X| \cdot d$, and so $J[X]$ has a vertex of degree at most $2d$. Thus, there exists a proper coloring $\tau$ of $J$ with $2d+1$ colors. We claim that $\tau$ is the required coloring in Claim \ref{lem:digraph degeneracy coloring}. Indeed, fix any ordered edge $\bm{x} = (x_1,\dots,x_r)$ which is monochromatic under $\tau$. Then for every 
$1 \leq j \neq k \leq r$ we have $(x_j,x_k) \notin E(D)$ and hence $w(x_j,x_k) < \theta$. Now, by \eqref{eq:h arc-bound}, we conclude that 
$\mathfrak{h}(x_1,\dots,x_r) < r(r-1)\theta = \zeta$, as required, using the choice of $\theta$. Thus, Claim \ref{lem:digraph degeneracy coloring} holds with $L := 2d+1$. This completes the proof.  
\end{proof}

\begin{proof}[Proof of Claim \ref{lem:comparison}]
We first introduce some additional definitions. 
Recall that by the definition of being MTN $r$-partite (see Definition \ref{def:charac}), for every $v \in V_2 \cup \dots \cup V_r$ and $i \in [m]$ there exists $c_i(v) \in [r]$, such that for every 
$u \in V(T_i)$, if there is an edge containing $u,v$ then $\phi_i(u) = c_i(v)$. 
For $i \in [m]$ and $j \in [r]$, let $W_{i,j}$ be the set of all $v \in V_2 \cup \dots \cup V_r$ such that $c_i(v) = j$.
Thus, for every $i \in [m]$, the sets $W_{i,1},\dots,W_{i,r}$ partition 
$V_2 \cup \dots \cup V_r$.\footnote{It is instructive to think of the vertices $v \in V_2 \cup \dots \cup V_r$ as assigned to the vertices of the hypercube $[r]^m$ via the map 
$v \mapsto (c_1(v),\dots,c_m(v))$. The sets $W_{i,1},\dots,W_{i,r}$ correspond to slices of this hypercube in direction $i$.}
Also, for $i \in [m]$ and $j \in [r]$, let $A_{i,j}$ denote the set of all (not necessarily injective) functions $\alpha_j : W_{i,j} \rightarrow V(G)$. For each $i \in [m]$, the cartesian product 
$A_{i,1} \times \dots \times A_{i,r}$ is in correspondence with $\mathbf{A}$, because $W_{i,1},\dots,W_{i,r}$ partition 
$V_2 \cup \dots \cup V_r$; namely, the correspondence is via $\alpha_{i,j} := \bm{\alpha}|_{W_{i,j}} \in A_{i,j}$ for $j \in [r]$. Below we will use this correspondence to treat $\bm{\alpha} \in \bm{A}$ as elements of 
$A_{i,1} \times \dots \times A_{i,r}$.

Crucially, observe that for every $x \in V(G)$, 
$i \in [m]$, $j \in [r]$ and 
$\bm{\alpha} \in \bm{A}$, whether $x$ is $(i,j)$-compatible with $\bm{\alpha}$ depends only on the restriction of $\bm{\alpha}$ to $W_{i,j}$ (which belongs to $A_{i,j}$). 
Indeed, this is because if 
$e \in E_H(V(T_i),V_2,\dots,V_r)$ is such that the vertex of $e$ in $V_1$ has $\phi_i$-color $j$, then all other vertices of $e$ are in $W_{i,j}$. 
It follows that for every 
$x \in V(G)$ and $i \in [m], j \in [r]$, there is a subset $B_{i,j}(x) \subseteq A_{i,j}$ such that for every $\bm{\alpha} \in \bm{A}$, the vertex $x$ is 
$(i,j)$-compatible with $\bm{\alpha}$ if and only if
$\bm{\alpha}|_{W_{i,j}} \in B_{i,j}(x)$ (in other words, this is the definition of the set 
$B_{i,j}(x)$).
Therefore, for $i \in [m]$ and $\bm{\alpha} \in \bm{A}$, an $r$-tuple $(x_1,\dots,x_r) \in V(G)^r$ is $i$-compatible with $\bm{\alpha}$ if and only if 
$\bm{\alpha} \in 
B_{i,1}(x_1) \times \dots \times B_{i,r}(x_r)$, where we identify $\bm{\alpha}$ with $(\alpha_{i,1},\dots,\alpha_{i,r}) \in A_{i,1} \times \dots \times A_{i,r}$ via the correspondence described above. In other words,
$$
\mathcal{C}_i(x_1,\dots,x_r) = 
B_{i,1}(x_1) \times \dots \times B_{i,r}(x_r).
$$

Next, for each $i \in [m]$, consider all
$(\alpha_{i,1},\dots,\alpha_{i,r}) \in A_{i,1} \times \dots \times A_{i,r}$ which correspond (via the above correspondence between $A_{i,1} \times \dots \times A_{i,r}$ and $\bm{A}$) to an element of $\mathcal{B}_i$. We can treat the collection of such 
$(\alpha_{i,1},\dots,\alpha_{i,r})$ as an $r$-partite $r$-graph with parts $A_{i,1},\dots,A_{i,r}$. Denote this $r$-partite $r$-graph by $R_i$. Crucially, combining all of the above, we can write the set 
$\mathcal{C}_i(x_1,\dots,x_r) \cap \mathcal{B}_i$ (appearing in the definition of 
$\mathfrak{h}(x_1,\dots,x_r)$) as
$
E_{R_i}(B_{i,1}(x_1),\dots,B_{i,r}(x_r)).
$
Therefore,
$$
h_i(x_1,\dots,x_r) := 
\frac{1}{n^{|V_2| + \dots + |V_r|}} \cdot 
|\mathcal{C}_i(x_1,\dots,x_r) \cap \mathcal{B}_i| = 
\frac{e_{R_i}(B_{i,1}(x_1),\dots,B_{i,r}(x_r))}{\prod_{j=1}^r |A_{i,j}|}.
$$
Here we used that
$\prod_{j=1}^r |A_{i,j}| = |\bm{A}| = 
n^{|V_2| + \dots + |V_r|}$.
Note also that 
\begin{equation}\label{eq:h_i sum}
\mathfrak{h}(x_1,\dots,x_r) = 
\sum_{i=1}^m h_i(x_1,\dots,x_r)
\end{equation}
by the definition of $\mathfrak{h}$ (see \eqref{eq:definition of h}). 

With the above preparation, we expressed each $h_i$ ($i = 1,\dots,m$) in the form appearing in Lemma \ref{lem:regularity lemma approximation}. Thus, applying this lemma with $h := h_i$ and with parameter $\frac{\zeta}{m}$, we obtain a coloring $\sigma_i$ of $V(G)$ with $K_0 := K_{\ref{lem:regularity lemma approximation}}(r,\frac{\zeta}{m})$ colors such that if $x_1,\dots,x_r,y_1,\dots,y_r \in V(G)$ belong to the same color class, then 
$|h_i(x_1,\ldots,x_r)-h_i(y_1,\dots,y_r)| \le 
\frac{\zeta}{m}$. Let $\sigma$ be the product coloring $\sigma(x) := (\sigma_1(x),\dots,\sigma_m(x))$. If $x_1,\dots,x_r,y_1,\dots,y_r \in V(G)$ all have the same color under $\sigma$, then by \eqref{eq:h_i sum} and the triangle inequality, we get
$$
|\mathfrak{h}(x_1,\dots,x_r) - \mathfrak{h}(y_1,\dots,y_r)| \leq
\sum_{i=1}^m 
|h_i(x_1,\ldots,x_r)-h_i(y_1,\dots,y_r)| \leq 
m \cdot \frac{\zeta}{m} = \zeta, 
$$
as required. Thus, taking $K := K_0^m$ suffices. 
This completes the proof. 

\end{proof}

\bibliographystyle{abbrv}
\bibliography{bibliography.bib}

\end{document}